\documentclass[10pt,reqno]{article}

\usepackage{amsthm,amsmath,amssymb,amsbsy,amsfonts,graphics,epsfig,graphicx,mathdots,cleveref}

\newcommand{\C}{{\mathbb C}}

\newcommand{\N}{{\mathbb N}}

\newcommand{\T}{{\mathbb T}}

\newcommand{\beq}{\begin{equation}}
	\newcommand{\eeq}{\end{equation}}

\newtheorem{theo}{{\bf Theorem}}[section]
\newtheorem{cor}[theo]{{\bf Corollary}}
\newtheorem{lem}[theo]{{\bf Lemma}}
\newtheorem{Prop}[theo]{{\bf Proposition}}

\newcounter{definition}
\newenvironment{defn}[1][]{\refstepcounter{definition}\par\medskip
	\noindent \textbf{Definition~\thedefinition. #1} \rmfamily}{\medskip}

\newcounter{example}
\newenvironment{ex}[1][]{\refstepcounter{example}\par\medskip
	\noindent \textbf{Example~\theexample. #1} \rmfamily}{\medskip}

\newcounter{remark}   
\newenvironment{rem}[1][]{\refstepcounter{remark}\par\medskip
	\noindent \textbf{Remark~\theremark. #1} \rmfamily}{\medskip}

\numberwithin{equation}{section}

\author{A. Bourget and T. McMillen \footnote{\textbf{Mailing address}: Department of Mathematics, California State University (Fullerton),
		McCarthy Hall 154, Fullerton CA 92834 (US). \textbf{Email address}: abourget@fullerton.edu, \mbox{tmcmillen@fullerton.edu}} \\ Department of Mathematics \\ California State University, Fullerton}

\title{Stability Classification of Multidimensional Discrete Systems with Commuting Matrices}

\date{ }

\begin{document}
	
\maketitle

\begin{abstract}
We establish a complete stability classification for
multidimensional discrete systems
\[
x_\alpha=\sum_{k=1}^m A_k x_{\alpha-e_k}
\]
with pairwise commuting coefficient matrices, under
uniformly bounded boundary data prescribed on the
open coordinate faces and attractivity understood
in the sense of Pringsheim convergence.
The classification is expressed in terms of the
joint spectrum and the structure of the corresponding
joint generalized eigenspaces. We show that the
system is asymptotically stable when the maximum
$\ell^1$-norm of its joint characters is less than
one, and unstable when this maximum exceeds one.
At the critical threshold, the system is neutrally
stable if and only if every critical joint block
is semisimple; otherwise, it is unstable.
The proof of instability in the nonsemisimple
critical case combines a reduction to
two-dimensional invariant subquotients with
probabilistic estimates for negative multinomial
distributions, including cases of cancellation
among the nilpotent coefficients.
Our results extend previous classifications for
two-dimensional systems and simultaneously
diagonalizable matrix families to arbitrary
commuting families in any finite dimension.
\end{abstract}




\section{Introduction} \label{sec:introduction}

Multidimensional discrete systems describe processes whose states evolve
along several independent discrete directions. Their study has its origins
in the state-space models introduced by Fornasini and Marchesini
\cite{FM78,FM80}, with applications to multidimensional filtering,
signal processing, and systems theory. 
For a survey of subsequent developments in
the theory and applications of two-dimensional
Fornasini--Marchesini systems, see
\cite{GaRo18}.
Unlike ordinary discrete-time
systems, their stability depends not only on the coefficient matrices
but also on the admissible boundary data and the notion of convergence.
The distinction between various stability concepts in this setting has
been emphasized, for instance, in \cite{BaCl18,BaCl23TAC}. In the present paper,
we consider bounded boundary data on the open coordinate faces and
attractivity in the sense of Pringsheim convergence, as in \cite{BoMc26}.

Stability of asynchronous two-dimensional
Fornasini--Marchesini systems has also been
investigated using matrix-theoretic methods
\cite{BhKaSu01}.
For two-dimensional Fornasini--Marchesini
systems, Bachelier et al.~\cite{BaCl23}
obtained a necessary and sufficient criterion
for asymptotic stability when the coefficient
matrices commute and one of them is
diagonalizable. Their analysis considers
boundary data in $c_0$ and a stronger notion
of convergence than Pringsheim convergence.
Stability criteria for higher-dimensional discrete
systems have also been developed using generalized
Roesser state-space models \cite{KaTaAg24}.
In \cite{BoMc26S}, we studied commuting
pairs without diagonalizability assumptions
and established a complete stability
classification under the bounded boundary
conditions considered here. More recently,
we extended the general spectral criterion
for asymptotic stability to arbitrary
dimensions in \cite{BoMc26}, obtaining
a complete classification for simultaneously
diagonalizable matrix families. The question
addressed in the present paper is whether
this classification extends to arbitrary
commuting families in higher dimensions. Although the joint spectral structure extends naturally
to commuting families, the instability analysis at the
critical threshold must account for interactions among
an arbitrary number of discrete directions.

We consider multidimensional generalizations of
the two-dimensional Fornasini--Marchesini
recurrence
\[
x_{i,j}=A_1x_{i-1,j}+A_2x_{i,j-1}.
\]
In $m$ discrete dimensions, the system takes
the form
\[
x_\alpha=\sum_{k=1}^m A_kx_{\alpha-e_k},
\qquad \alpha\in\mathbb N^m,
\]
where $A_1,\ldots,A_m\in M_n(\mathbb C)$ are
pairwise commuting, $\alpha=(\alpha_1,\ldots,
\alpha_m)$ is a multi-index, and $e_k$ is
the $k$th coordinate vector. Thus
$\alpha-e_k$ is obtained by decreasing the
$k$th component of $\alpha$ by one.
The classification is expressed in terms of
the joint spectrum $\sigma(A_1,\ldots,A_m)$
and the corresponding joint generalized
eigenspaces.


For $z=(z_1,\ldots,z_m)\in\mathbb C^m$, let
\[
P(z)=\sum_{k=1}^m z_kA_k.
\]
We define the maximal toral spectral radius by
\begin{equation}
\label{toral}
\rho_{\mathbb T}(A_1,\ldots,A_m)
=\max_{z\in\mathbb T^m}\rho(P(z)),
\end{equation}
where $\mathbb T$ is the unit circle and
$\rho$ denotes the spectral radius.

For commuting matrices, Lemma~\ref{rhochar} shows that
\[
\rho_{\mathbb T}(A_1,\ldots,A_m)
=
\max_{a\in\sigma(A_1,\ldots,A_m)}
\sum_{k=1}^m |a_k|.
\]
We prove that the system is asymptotically stable
when $\rho_{\mathbb T}<1$ and unstable when
$\rho_{\mathbb T}>1$. At the critical threshold
$\rho_{\mathbb T}=1$, it is neutrally stable if
and only if every critical joint block is
semisimple; otherwise, it is unstable.
As illustrated by Example~\ref{ex:unstable},
semisimplicity of the critical eigenvalues
of individual toral pencils does not suffice
for Lyapunov stability; the joint generalized
eigenspace structure is essential.



The main difficulty is therefore the critical
nonsemisimple case. We use the joint generalized
eigenspace decomposition to reduce the problem
to individual blocks, and show that every nonzero
commuting nilpotent family admits a two-dimensional
invariant subquotient of a particularly simple form.
While this reduction extends the approach used
for commuting pairs in \cite{BoMc26S}, the
higher-dimensional instability argument requires
an analysis of negative multinomial distributions
arising from the boundary representation.
A particular difficulty arises when the
nilpotent coefficients satisfy a cancellation
condition that causes the first-moment estimate
to vanish.
In this case,
we use second- and fourth-moment estimates to show
that the total absolute coefficient mass nevertheless
grows without bound. This establishes instability
without requiring any of the coefficient matrices
to be diagonalizable.

The paper is organized as follows. Section~\ref{sec:preliminaries}
recalls the stability notions and the results from \cite{BoMc26} used
below. Section~\ref{sec:joint-spectrum} develops the joint spectral
structure and the invariant-subquotient reduction. The main stability
classification is proved in Section~\ref{sec:classification}.
Section~\ref{sec:consequences} gives examples and a sufficient condition
involving the individual spectral radii, together with a counterexample
showing the importance of commutativity.

\section{Definitions, notation, and preliminary results}
\label{sec:preliminaries}

Throughout the paper, $m\geq2$ and $A_1,\ldots,A_m\in\mathcal M_n(\C)$
are pairwise commuting matrices. We write $\N=\{1,2,\ldots\}$ and
$\N_0=\N\cup\{0\}$. For $\alpha\in\N_0^m$ and $z\in\C^m$ we use
\[
|\alpha|=\sum_{k=1}^m\alpha_k,\qquad
z^\alpha=\prod_{k=1}^m z_k^{\alpha_k},\qquad
A^\alpha=\prod_{k=1}^m A_k^{\alpha_k},\qquad
\binom{|\alpha|}{\alpha}=\frac{|\alpha|!}{\alpha_1!\cdots\alpha_m!}.
\]
Here $A^0=I$, and $e_k$ denotes the $k$th coordinate vector.
We write $\mathbb D$ for the open unit disk and $\mathbb T$ for the
unit circle. All vector norms are fixed but arbitrary.

We study the $m$-dimensional discrete system
$\mathcal S(A_1,\ldots,A_m)$ given by
\begin{equation}\label{eq:comm-system}
	x_\alpha=\sum_{k=1}^m A_kx_{\alpha-e_k},\qquad \alpha\in\N^m.
\end{equation}

The boundary consists of the open coordinate faces
\[
\mathcal H=\{\beta\in\N_0^m:
\text{$\beta$ has exactly one zero component}\}.
\]
We prescribe $x_\beta=\varphi_\beta$ for
$\beta\in\mathcal H$, where
$\varphi\in\ell^\infty(\mathcal H;\C^n)$, with
\[
\|\varphi\|_{\infty,\mathcal H}
=\sup_{\beta\in\mathcal H}\|\varphi_\beta\|.
\]
Every predecessor $\alpha-e_k$ in
\eqref{eq:comm-system} is either an interior
point or belongs to $\mathcal H$. Thus the
recurrence uniquely determines the solution
on $\N^m$ by induction on $|\alpha|$.

\begin{defn}\label{def:comm-stability}
	The system $\mathcal S(A_1,\ldots,A_m)$ is
	\begin{enumerate}
		\item[(a)] \emph{Lyapunov stable} if for every $\varepsilon>0$ there
		exists $\delta>0$ such that $\|\varphi\|_{\infty,\mathcal H}<\delta$
		implies $\|x_\alpha\|<\varepsilon$ for all $\alpha\in\N^m$;
		\item[(b)] \emph{attractive} if there exists $\delta>0$ such that
		$\|\varphi\|_{\infty,\mathcal H}<\delta$ implies $x_\alpha\to0$
		in the sense of Pringsheim;
		\item[(c)] \emph{asymptotically stable} if it is Lyapunov stable and attractive;
		\item[(d)] \emph{neutrally stable} if it is Lyapunov stable but not attractive;
		\item[(e)] \emph{unstable} if it is not Lyapunov stable.
	\end{enumerate}
\end{defn}

Here $x_\alpha\to0$ in the sense of Pringsheim means that for every
$\varepsilon>0$ there is $N\in\N$ such that $\|x_\alpha\|<\varepsilon$
whenever $\alpha_k\geq N$ for all $k$. In particular, no decay is
required when some coordinates remain bounded. 
By linearity, attractivity is equivalent to
Pringsheim convergence to zero for every bounded
boundary condition. Similarly, Lyapunov stability
is equivalent to the existence of a constant
$C>0$ such that
\begin{equation}\label{eq:comm-uniform-bound}
	\sup_{\alpha\in\N^m}\|x_\alpha\|
	\leq C\|\varphi\|_{\infty,\mathcal H}
	\qquad\bigl(\varphi\in\ell^\infty(\mathcal H;\C^n)\bigr).
\end{equation}
These notions are independent of the chosen norm on $\C^n$. 

For $\alpha\in\N^m$ and $1\leq i\leq m$ define
\[
\mathcal R_i(\alpha)=\bigl\{\beta\in\N_0^m:
\beta_i=\alpha_i-1,\quad
0\leq\beta_k\leq\alpha_k-1\ \text{for }k\ne i\bigr\}.
\]
The general boundary representation from \cite{BoMc26} takes a
particularly simple form in the commuting case.

\begin{Prop}[Boundary representation]\label{prop:comm-representation}
	For every bounded boundary condition $\varphi$, the solution of
	\eqref{eq:comm-system} satisfies
	\begin{equation}\label{eq:comm-representation}
		x_\alpha=\sum_{i=1}^m\sum_{\beta\in\mathcal R_i(\alpha)}
		\binom{|\beta|}{\beta}A^\beta A_i
		\varphi_{\alpha-\beta-e_i},\qquad \alpha\in\N^m.
	\end{equation}
\end{Prop}

\begin{proof}
	In the general representation of \cite{BoMc26}, the coefficient
	corresponding to $\beta$ is the sum of all ordered products with
	$\beta_k$ occurrences of $A_k$. Every such product equals $A^\beta$,
	and there are $\binom{|\beta|}{\beta}$ of them. Substitution into
	that representation gives \eqref{eq:comm-representation}.
\end{proof}


We recall the following
results from \cite{BoMc26}; their proofs are not repeated here.

\begin{theo}[Generalized Fornasini--Marchesini theorem] \label{thm:comm-FM}
	The following conditions are equivalent:
	\begin{enumerate}
		\item[(a)] $\mathcal S(A_1,\ldots,A_m)$ is asymptotically stable;
		\item[(b)] $\rho(P(z))<1$ for all $z\in\mathbb T^m$;
		\item[(c)] $\rho(P(z))<1$ for all $z\in\overline{\mathbb D}^{\,m}$;
		\item[(d)] $\det(I-P(z))\ne0$ for all
		$z\in\overline{\mathbb D}^{\,m}$.
	\end{enumerate}
\end{theo}

Moreover, the general instability criterion in \cite{BoMc26} gives
\begin{equation}\label{eq:comm-instability}
	\rho_{\mathbb T}(A_1,\ldots,A_m)>1
	\quad\Longrightarrow\quad
	\mathcal S(A_1,\ldots,A_m)\text{ is unstable}.
\end{equation}

Thus the general spectral criteria determine
stability whenever $\rho_{\mathbb T}\ne1$.
The characterization of stability in the
critical case $\rho_{\mathbb T}=1$ remains
open for arbitrary coefficient matrices.
In this paper, we resolve this question
for commuting matrices.

\begin{rem}  \label{rem:rotations}
A useful invariance will allow us to normalize critical spectral
data. For $\omega\in\mathbb T^m$, the substitution
$y_\alpha=\omega^\alpha x_\alpha$ transforms
$\mathcal S(A_1,\ldots,A_m)$ into
$\mathcal S(\omega_1A_1,\ldots,\omega_mA_m)$.
Because $|\omega^\alpha|=1$, this bijection preserves all five
stability properties.
\end{rem}

Finally, the scalar case has the following complete classification
\cite{BoMc26}. We write $\|a\|_1=\sum_{k=1}^m|a_k|$
for $a\in\C^m$.
\begin{lem}\label{scalar}
	The scalar system $\mathcal S(a_1,\ldots,a_m)$ is
	\begin{enumerate}
		\item[(a)] asymptotically stable if $\|a\|_1<1$;
		\item[(b)] neutrally stable if $\|a\|_1=1$;
		\item[(c)] unstable if $\|a\|_1>1$.
	\end{enumerate}
\end{lem}

As shown in \cite[Theorem~6.2]{BoMc26}, the scalar
classification extends directly to simultaneously
diagonalizable coefficient matrices. Indeed, in a
common eigenbasis, the system decomposes into
independent scalar systems. The main result of
this paper extends this classification to arbitrary
commuting matrices, for which the structure of
the joint generalized eigenspaces becomes essential.

\section{Joint spectral structure} 
\label{sec:joint-spectrum}

By simultaneous unitary triangularization \cite[Theorem 2.3.3]{HoJo85}, there
exists a unitary matrix $U$ such that
\begin{equation}\label{triang}
	T_k=UA_kU^{-1}=
	\begin{bmatrix}
		a_{k,1}& * & \cdots & *\\
		& a_{k,2}&\ddots&\vdots\\
		&        &\ddots&*\\
		&        &      &a_{k,n}
	\end{bmatrix},
	\qquad k=1,\ldots,m.
\end{equation}
The set of distinct diagonal tuples
\[
\sigma(A_1,\ldots,A_m)
=\bigl\{(a_{1,j},\ldots,a_{m,j}):
1\leq j\leq n\bigr\}
\]
is called the \emph{joint spectrum} of the family,
and its elements are called \emph{joint characters}.
For recent work on the computation of joint
eigenvalues of commuting matrix families,
see \cite{HeKrPl25}.
Equivalently, $a=(a_1,\ldots,a_m)$ is a joint
character if and only if there exists a nonzero
vector $v\in\C^n$ such that
\[
A_kv=a_kv,\qquad k=1,\ldots,m.
\]


For commuting matrices, the joint spectrum
provides an explicit formula for the maximal
toral spectral radius defined in~\eqref{toral}.

\begin{lem}\label{rhochar}
	\begin{equation}\label{eq:joint-rho}
		\rho_{\mathbb T}(A_1,\ldots,A_m) =\max_{a\in\sigma(A_1,\ldots,A_m)}\|a\|_1.
	\end{equation}
\end{lem}

\begin{proof}
	For $z\in\mathbb T^m$, the matrix $UP(z)U^{-1}$ is upper
	triangular with diagonal entries $\sum_k z_ka_{k,j}$, so
	\[
	\rho(P(z))=\max_{a\in\sigma(A_1,\ldots,A_m)}
	\left|\sum_{k=1}^m z_ka_k\right|.
	\]

	Taking the maximum over $z\in\mathbb T^m$,
	we obtain
	\[
	\begin{aligned}
		\rho_{\mathbb T}(A_1,\ldots,A_m)
		&=\max_{a\in\sigma(A_1,\ldots,A_m)}
		\max_{z\in\mathbb T^m}
		\left|\sum_{k=1}^m z_ka_k\right|\\
		&=\max_{a\in\sigma(A_1,\ldots,A_m)}
		\|a\|_1,
	\end{aligned}
	\]
	where the last equality follows by choosing
	$z_k=\overline{a_k}/|a_k|$ when $a_k\ne0$,
	and any $z_k\in\mathbb T$ otherwise.
\end{proof}

For each joint character $a$, define its
\emph{joint generalized eigenspace} by
\[
E_a=\bigcap_{k=1}^m\ker\left((A_k-a_kI)^n\right).
\]
By the joint generalized eigenspace decomposition
for commuting operators
\cite[Chapter~6, Theorem~14 and Corollary~15]{Lax07},
we have
\begin{equation}\label{eq:joint-decomposition}
	\C^n=\bigoplus_{a\in\sigma(A_1,\ldots,A_m)}E_a.
\end{equation}
Each $E_a$ is invariant under all $A_k$, and on this space
\begin{equation}\label{eq:joint-block}
	A_k|_{E_a}=a_k I+N_k,\qquad k=1,\ldots,m,
\end{equation}
where the $N_k$ are commuting nilpotent operators (depending on $a$).  We call the joint block corresponding to $a$ \emph{semisimple} if
$N_1=\cdots=N_m=0$, or equivalently, if
\[ A_k|_{E_a}=a_kI,\qquad k=1,\ldots,m. \]
A joint character $a$ is called \emph{critical}
if $\|a\|_1=1$. In view of Lemma~\ref{rhochar}, the critical spectral regime
$\rho_{\mathbb T}=1$ means that all characters satisfy
$\|a\|_1\leq1$ and at least one is critical.

The next lemma reduces any nonsemisimple joint block to a nontrivial two-dimensional invariant subquotient.

\begin{lem}\label{nilpotent-subquotient}
Let $N_1,\ldots,N_m$ be commuting nilpotent operators on a finite-dimensional complex vector space $V$, not all zero. Then there exist common invariant subspaces $L\subset W\subset V$ with $\dim(W/L)=2$ such that the operators induced on $W/L$ have, in a common basis, the matrices
\[ \widetilde N_k= c_k\begin{bmatrix}0&1\\0&0\end{bmatrix}, \qquad k=1,\ldots,m, \]
where $c_1,\ldots,c_m\in\C$ are not all zero.
\end{lem}

\begin{proof}

Let $\mathcal J$ be the nonunital algebra generated by $N_1,\ldots,N_m$. Since the generators commute and are nilpotent, every sufficiently long product of generators vanishes.
Thus $\mathcal J$ is nilpotent. 

As at least one $N_k$ is nonzero, we may choose $v\in V$ such that $\mathcal Jv\ne\{0\}$.  Set
\[ W=\C v+\mathcal Jv. \]
Since $N_k\in\mathcal J$ and $N_k(\mathcal Jv)\subseteq\mathcal J^2v \subseteq\mathcal Jv$, we have $N_kW\subseteq\mathcal Jv\subseteq W$ for every $k$. Thus $W$ is invariant under $N_1,\ldots,N_m$.

Nilpotency implies that $v\notin\mathcal Jv$. Indeed, if $v\in\mathcal Jv$, then $v\in\mathcal J^rv$ for every $r\geq1$, contradicting the nilpotency of $\mathcal J$. Similarly, if $\mathcal Jv=\mathcal J^2v$, then $\mathcal Jv=\mathcal J^rv$ for every $r\geq1$, which would imply $\mathcal Jv=\{0\}$, again a contradiction.

Since $\mathcal J^2v$ is a proper subspace of $\mathcal Jv$, we may choose a hyperplane $L$ of $\mathcal Jv$ containing $\mathcal J^2v$. In particular,
\[ \dim(\mathcal Jv/L)=1. \]
For every $k$, we have
\[ N_kL\subseteq N_k(\mathcal Jv) \subseteq\mathcal J^2v\subseteq L,\]
so $L$ is invariant under each $N_k$.

Moreover, since $v\notin\mathcal Jv$, the sum $W=\C v+\mathcal Jv$ is direct. Consequently,
\[ \dim(W/L) =\dim(\C v)+\dim(\mathcal Jv/L) =1+1=2. \]

Choose $u\in\mathcal Jv\setminus L$. Since
$\dim(\mathcal Jv/L)=1$ and $v\notin\mathcal Jv$,
the vectors $u+L$ and $v+L$ form a basis of $W/L$.

For each $k$, we have
\[ N_ku\in\mathcal J^2v\subseteq L, \]
so the induced operator $\widetilde N_k$ annihilates $u+L$. Moreover, since $\mathcal Jv=L\oplus\C u$ and $N_kv\in\mathcal Jv$, there exists $c_k\in\C$ such that
\[ N_kv-c_ku\in L. \]
Thus
\[ \widetilde N_k(u+L)=0,\qquad \widetilde N_k(v+L)=c_k(u+L), \]
and hence, relative to the basis
$\{u+L,v+L\}$,
\[ \widetilde N_k= c_k\begin{bmatrix}0&1\\0&0\end{bmatrix}. \]

Finally, not all $c_k$ can vanish. Otherwise,
$N_kv\in L$ for every $k$. Since every vector
in $\mathcal Jv$ is a linear combination of
vectors $N_kv$ and vectors in
$\mathcal J^2v\subseteq L$, we would have
$\mathcal Jv\subseteq L$, a contradiction.
\end{proof}

\begin{lem}[Stability of invariant subquotients] \label{lem:subquotient-stability}
Let $W$ and $L$ be common invariant subspaces of $A_1,\ldots,A_m$, with $L\subseteq W$. If $\mathcal S(A_1,\ldots,A_m)$ is Lyapunov stable, then so is the system induced on $W/L$.
\end{lem}

\begin{proof}
	Lyapunov stability of the original system
	implies stability of its restriction to $W$,
	since every solution with boundary values in
	$W$ remains in $W$.
	
	Let $\pi:W\to W/L$ be the quotient map, and
	let $B_k$ be the operator induced by $A_k$ on
	$W/L$. Choose a linear section
	$s:W/L\to W$ satisfying $\pi s=I$.
	
	Given any bounded boundary condition $\psi$
	for the quotient system, set
	$\varphi_\alpha=s\psi_\alpha$ on the boundary.
	Since $s$ is linear and the spaces are
	finite-dimensional, $\varphi$ is bounded.
	Let $x$ be the corresponding solution of the
	restricted system on $W$. By Lyapunov stability,
	$x$ is bounded.

	Since $\pi A_k|_W=B_k\pi$ for every $k$,
	the sequence $\pi x$ satisfies the quotient
	recurrence with boundary values $\psi$.
	By uniqueness, it is the corresponding
	quotient solution. Moreover, the stability
	estimate \eqref{eq:comm-uniform-bound} gives
	\[
	\begin{aligned}
		\sup_{\alpha\in\N^m}\|\pi x_\alpha\|
		&\leq \|\pi\|\sup_{\alpha\in\N^m}\|x_\alpha\|\\
		&\leq C\|\pi\|\,\|s\|
		\|\psi\|_{\infty,\mathcal H}.
	\end{aligned}
	\]
	Hence the quotient system is Lyapunov stable.
\end{proof}

\section{Stability classification} 
\label{sec:classification}

We now characterize the stability of multidimensional
systems with commuting coefficient matrices in terms of
their joint spectral structure. By Lemma~\ref{rhochar},
the spectral threshold for stability is determined by
the quantities $\|a\|_1$, where $a$ ranges over the
joint spectrum. In particular, the system is
asymptotically stable when all joint characters satisfy
$\|a\|_1<1$, and unstable when at least one satisfies
$\|a\|_1>1$.

It remains to characterize stability in the critical
case, when the maximum of $\|a\|_1$ over the joint
spectrum equals one. As we shall see, the decisive
property is the semisimplicity of the critical joint
blocks: nonzero nilpotent parts on these blocks lead
to instability, whereas semisimple critical blocks
give rise to neutral stability. The following theorem
provides the complete classification.

\begin{theo}[Stability classification] \label{thm:classification}
The system $\mathcal S(A_1,\ldots,A_m)$ satisfies the following classification:
	\begin{itemize}
		\item[(a)] If $\rho_{\mathbb T}(A_1,\ldots,A_m)<1$, then $\mathcal S(A_1,\ldots,A_m)$ is asymptotically stable.
		\item[(b)] If $\rho_{\mathbb T}(A_1,\ldots,A_m)=1$ and every critical joint block is semisimple, then $\mathcal S(A_1,\ldots,A_m)$ is neutrally stable.
		\item[(c)] If $\rho_{\mathbb T}(A_1,\ldots,A_m)>1$, or if $\rho_{\mathbb T}(A_1,\ldots,A_m)=1$ and at least one critical joint block is not semisimple, then $\mathcal S(A_1,\ldots,A_m)$ is unstable.
	\end{itemize}
\end{theo}

\begin{proof}
\noindent Part (a) follows immediately from Theorem~\ref{thm:comm-FM} and Lemma~\ref{rhochar}.
	
\smallskip
	
\noindent (b)  Since the joint generalized eigenspaces $E_a$ are invariant under each $A_k$, the system decomposes as the direct sum of its restrictions to these subspaces. Consequently, the system is Lyapunov stable if and only if each restricted system is Lyapunov stable.

If $\|a\|_1<1$, then the restriction of the system to $E_a$ is asymptotically stable by part~(a). If $a$ is critical, the corresponding joint block is semisimple by assumption, so
\[ A_k|_{E_a}=a_kI, \qquad k=1,\ldots,m. \]
Thus the restriction to $E_a$ is a direct sum of $\dim E_a$ copies of the scalar system
\[ \mathcal S(a_1,\ldots,a_m),\]
which is neutrally stable by Lemma~\ref{scalar}. It follows that the full system is Lyapunov stable.
	
Since $\rho_{\mathbb T}(A_1,\ldots,A_m)=1$,  Theorem~\ref{thm:comm-FM} implies that the system is not asymptotically stable. Since it is Lyapunov stable, it is not attractive, and hence $\mathcal S(A_1,\ldots,A_m)$ is neutrally stable.
	
\medskip
	
\noindent (c)  If
$\rho_{\mathbb T}(A_1,\ldots,A_m)>1$,
instability follows from
\eqref{eq:comm-instability}.
It remains to consider the critical case
$\rho_{\mathbb T}(A_1,\ldots,A_m)=1$
when some critical joint block is not
semisimple.

 Let
	\[
	a=(a_1,\ldots,a_m)\in\sigma(A_1,\ldots,A_m)
	\]
	be such a critical joint character. On $E_a$,
	\[
	A_k|_{E_a}=a_kI+N_k,
	\qquad k=1,\ldots,m,
	\]
	where the $N_k$ are commuting nilpotent matrices and are not all zero.
	Since $a$ is critical,
	\[
	\sum_{k=1}^m|a_k|=1.
	\]
	
By Remark~\ref{rem:rotations}, after multiplying each $A_k$ by a suitable unimodular scalar, we may assume
	\[
	a_k=b_k\geq0,
	\qquad
	\sum_{k=1}^m b_k=1.
	\]
The nilpotent parts remain commuting and are still not all zero.  By Lemma~\ref{nilpotent-subquotient}, there exist common invariant subspaces $L\subset W\subset E_a$
such that the induced matrices on $W/L$ have the form
\[ B_k=b_kI+c_kN, \qquad N=\begin{bmatrix}0&1\\0&0\end{bmatrix}, \]
where the $c_k$ are not all zero. By Lemma~\ref{lem:subquotient-stability}, it suffices to show that $\mathcal S(B_1,\ldots,B_m)$ is not Lyapunov stable.

Set
\[ P:=\{k:b_k>0\}. \]
Then $P\neq\varnothing$. We shall construct coefficients whose $\ell^1$-mass tends to infinity.
	
\smallskip
	
\noindent \textit{Case 1: $c_q\neq0$ for some $q\notin P$.}

\smallskip
	
Choose $i\in P$. For $j\geq1$ and $\gamma=(\gamma_k)_{k\in P\setminus\{i\}}$, let
\[ \beta_i=j-1, \qquad \beta_q=1,\qquad \beta_k=\gamma_k\quad(k\in P\setminus\{i,q\}), \]
and set all remaining components of $\beta$ equal to zero.  Since $b_q=0$, we have $B_q=c_qN$. Moreover, $N^2=0$ implies that
\[ B_k^rN=(b_kI+c_kN)^rN=b_k^rN, \qquad r\geq0. \]
Consequently, using the commutativity of the $B_k$, we obtain
\[ \begin{aligned}
	B^\beta B_i
	&=B_i^j B_q
	\prod_{k\in P\setminus\{i\}}B_k^{\gamma_k}\\
	&=c_qb_i^j
	\prod_{k\in P\setminus\{i\}}b_k^{\gamma_k}N.
\end{aligned} 
\]

Consequently, since $Ne_2=e_1$,
\[
\binom{|\beta|}{\beta}B^\beta B_i e_2
=d_j(\gamma)e_1,
\]
where
\[
d_j(\gamma)
=
\binom{j+|\gamma|}{j-1,1,\gamma}
c_q b_i^j
\prod_{k\in P\setminus\{i\}}b_k^{\gamma_k}.
\]


Set
\[ T_j=\sum_\gamma |d_j(\gamma)|. \]
To evaluate this sum, let
\[ X_j=(X_{j,k})_{k\in P\setminus\{i\}} \]
be a random vector with the negative multinomial distribution
\[ \mathbb P(X_j=\gamma) = \binom{j-1+|\gamma|}{j-1,\,\gamma} b_i^j \prod_{k\in P\setminus\{i\}}b_k^{\gamma_k}, \]
where $\gamma\in\N_0^{P\setminus\{i\}}$. Thus $X_{j,k}$ counts the number of occurrences of category $k$ before the $j$th occurrence of category $i$.

Since
\[ \binom{j+|\gamma|}{j-1,\,1,\,\gamma} = (j+|\gamma|) \binom{j-1+|\gamma|}{j-1,\,\gamma}, \]
the expression for $d_j(\gamma)$ gives
\[ |d_j(\gamma)| = |c_q|\,(j+|\gamma|) \mathbb P(X_j=\gamma). \]
Consequently,
\[ T_j = |c_q|\,\mathbb E(j+|X_j|). \]
For the negative multinomial distribution,
\[ \mathbb E|X_j| = \frac{j(1-b_i)}{b_i}. \]
It follows that
\[ T_j = |c_q|\left(j+\frac{j(1-b_i)}{b_i}\right) = \frac{|c_q|}{b_i}\,j \longrightarrow\infty. \]

\smallskip
	
\noindent \textit{Case 2: $c_k=0$ whenever $b_k=0$.}

\smallskip
	
Again fix $i\in P$. For $\gamma=(\gamma_k)_{k\in P\setminus\{i\}}$, let
\[ \beta_i=j-1,\qquad \beta_k=\gamma_k\quad(k\in P\setminus\{i\}), \]
with all remaining components equal to zero. Since $N^2=0$,
\[ B_k^r=b_k^r \left(I+r\frac{c_k}{b_k}N\right), \qquad k\in P, \]
and hence
\[ \binom{|\beta|}{\beta}B^{\beta}B_i e_2 = p_j(\gamma) \left(e_2+L_j(\gamma)e_1\right),\]
where
\[ p_j(\gamma) = \binom{j-1+|\gamma|}{j-1,\,\gamma} b_i^j \prod_{k\in P\setminus\{i\}}b_k^{\gamma_k} \]
and
\[ L_j(\gamma) = \frac{jc_i}{b_i} + \sum_{k\in P\setminus\{i\}} \frac{c_k}{b_k}\gamma_k. \]
The numbers $p_j(\gamma)$ form the same negative multinomial distribution as above. If $X_j$ has this distribution, set
\[ S_j:=\mathbb E|L_j(X_j)|. \]
	
Since
\[ \mathbb E X_{j,k}=\frac{jb_k}{b_i}, \]
we have
\[ \mathbb E L_j(X_j) = \frac{j}{b_i}\sum_{k\in P}c_k. \]

If $\sum_{k\in P}c_k\ne0$, Jensen's inequality, applied to the convex function $z\mapsto |z|$ on $\C$, gives
\[ S_j =\mathbb E|L_j(X_j)| \geq \left|\mathbb E L_j(X_j)\right| = \frac{j}{b_i}\left|\sum_{k\in P}c_k\right|. \]
Since $b_i>0$ and $\sum_{k\in P}c_k\ne0$, the right-hand side tends to infinity linearly with $j$.

Suppose instead that
\[ \sum_{k\in P}c_k=0. \]

The negative multinomial vector $X_j$ admits
the representation
\[
X_j=Y_1+\cdots+Y_j,
\]
where the $Y_r$ are independent and identically
distributed random vectors with
\[
\mathbb P(Y_r=\gamma)
=
\binom{|\gamma|}{\gamma}
b_i\prod_{k\in P\setminus\{i\}}b_k^{\gamma_k},
\qquad
\gamma\in\N_0^{P\setminus\{i\}}.
\]
Indeed, $Y_r$ counts the occurrences of the
categories $k\ne i$ between the $(r-1)$st
and $r$th occurrences of category $i$.

Define
\[
Z_r=\frac{c_i}{b_i}
+\sum_{k\in P\setminus\{i\}}
\frac{c_k}{b_k}Y_{r,k}.
\]
Then the $Z_r$ are independent and identically
distributed complex random variables, and
\[
L_j(X_j)=Z_1+\cdots+Z_j.
\]
Since
\[
\mathbb EY_{r,k}=\frac{b_k}{b_i},
\]
the assumption $\sum_{k\in P}c_k=0$ gives
\[
\mathbb EZ_r
=\frac{c_i}{b_i}
+\sum_{k\in P\setminus\{i\}}
\frac{c_k}{b_i}
=0.
\]
Moreover, each $Y_{r,k}$ has moments of all
orders, so $\mathbb E|Z_r|^4<\infty$.
Finally, $\sigma^2:=\mathbb E|Z_r|^2>0$.
Indeed, if $\sigma^2=0$, then $Z_r=0$
almost surely. Since $Y_r$ assigns positive
probability to $0$ and to each standard basis
vector $e_k$, $k\in P\setminus\{i\}$,
this would imply $c_k=0$ for every $k\in P$,
a contradiction.

Since $L_j(X_j)=Z_1+\cdots+Z_j$, independence
and $\mathbb EZ_r=0$ give
\[
\mathbb E|L_j(X_j)|^2=j\sigma^2.
\]
Moreover, expanding the fourth moment and using
independence and the vanishing means, only terms
in which each index occurs at least twice can
contribute. There are $O(j^2)$ such terms, each
bounded in absolute value by $\mathbb E|Z_1|^4$.
Consequently,
\[
\mathbb E|L_j(X_j)|^4\leq Cj^2
\]
for some constant $C>0$ independent of $j$.

Applying H\"older's inequality with exponents
$p=3/2$ and $q=3$, we obtain
\[
\begin{aligned}
	\mathbb E|L_j(X_j)|^2
	&=\mathbb E\left(
	|L_j(X_j)|^{2/3}
	|L_j(X_j)|^{4/3}\right)\\
	&\leq
	\bigl(\mathbb E|L_j(X_j)|\bigr)^{2/3}
	\bigl(\mathbb E|L_j(X_j)|^4\bigr)^{1/3}.
\end{aligned}
\]
Therefore,
\[
\begin{aligned}
	S_j=\mathbb E|L_j(X_j)|
	&\geq
	\frac{\bigl(\mathbb E|L_j(X_j)|^2\bigr)^{3/2}}
	{\bigl(\mathbb E|L_j(X_j)|^4\bigr)^{1/2}}\\
	&\geq\frac{\sigma^3}{\sqrt C}\sqrt j
	\longrightarrow\infty.
\end{aligned}
\]

\medskip

We now complete the argument in both cases.
For each multi-index $\beta$ considered above,
let
\[
q_\beta=
\binom{|\beta|}{\beta}e_1^*B^\beta B_i e_2.
\]
Thus $q_\beta=d_j(\gamma)$ in Case~1,
whereas $q_\beta=p_j(\gamma)L_j(\gamma)$
in Case~2.


Let $Q_j=T_j$ in Case~1 and $Q_j=S_j$
in Case~2. Then
\[
Q_j=\sum_{\beta\in\mathcal I_j}|q_\beta|
\longrightarrow\infty,
\]
where $\mathcal I_j$ is the family of
multi-indices considered in the corresponding
case, all satisfying $\beta_i=j-1$.

Since all the terms in the sum are nonnegative,
we may choose a finite subset
$F_j\subseteq\mathcal I_j$ such that
\[
\sum_{\beta\in F_j}|q_\beta|
\geq\frac{Q_j}{2}.
\]

Choose $\alpha^{(j)}\in\N^m$ such that
\[
\alpha_i^{(j)}=j,\qquad
\alpha_k^{(j)}>
\max_{\beta\in F_j}\beta_k
\quad(k\ne i).
\]
Such a choice is possible because $F_j$ is
finite. For each $\beta\in F_j$, set
\[
\eta_\beta=\alpha^{(j)}-\beta-e_i.
\]
Then $(\eta_\beta)_i=0$, while
$(\eta_\beta)_k\geq1$ for $k\ne i$.
Thus $\eta_\beta$ belongs to the $i$th
boundary face. Moreover, the boundary points
$\eta_\beta$ are distinct, since the map
$\beta\mapsto\alpha^{(j)}-\beta-e_i$
is injective.

We now prescribe boundary data $\varphi^{(j)}$
by setting
\[
\varphi^{(j)}_{\eta_\beta}
=\theta_\beta e_2,\qquad \beta\in F_j,
\]
where $|\theta_\beta|=1$ and the phases are
chosen so that
\[
\theta_\beta q_\beta=|q_\beta|.
\]
For example, we may take
$\theta_\beta=\overline{q_\beta}/|q_\beta|$
when $q_\beta\ne0$, and $\theta_\beta=1$
otherwise. 
Set all other boundary values equal to zero.
Then
\[
\|\varphi^{(j)}\|_{\infty,\mathcal H}
=\|e_2\|.
\]
By Proposition~\ref{prop:comm-representation},
the first coordinate of the corresponding
solution $x^{(j)}$ satisfies
\[
\begin{aligned}
	e_1^*x^{(j)}_{\alpha^{(j)}}
	&=\sum_{\beta\in F_j}\theta_\beta q_\beta\\
	&=\sum_{\beta\in F_j}|q_\beta|
	\geq\frac{Q_j}{2}.
\end{aligned}
\]
Consequently,
\[
\frac{\|x^{(j)}_{\alpha^{(j)}}\|}
{\|\varphi^{(j)}\|_{\infty,\mathcal H}}
\geq
\frac{Q_j}{2\|e_1^*\|\|e_2\|}
\longrightarrow\infty.
\]
This contradicts the uniform stability
estimate \eqref{eq:comm-uniform-bound}.
Hence the quotient system is not Lyapunov
stable, and neither is the original system
by Lemma~\ref{lem:subquotient-stability}.
\end{proof}

Since attractivity requires convergence only in the
sense of Pringsheim, it imposes no conditions on
solutions along coordinate slabs where one or more
indices remain fixed. Thus, the definitions alone
do not rule out the possibility of a system that
is attractive but Lyapunov unstable, with solutions
that decay in the Pringsheim interior but become
unbounded along such slabs. The following corollary
shows that this cannot occur for commuting
coefficient matrices and gives a spectral
characterization of attractivity.

\begin{cor}
Let $A_1,\ldots,A_m$ be pairwise commuting matrices.
The following are equivalent:
\begin{enumerate}
\item[(a)] $S(A_1,\ldots,A_m)$ is attractive;
\item[(b)] $S(A_1,\ldots,A_m)$ is asymptotically stable;
\item[(c)] $\rho_{\mathbb T}(A_1,\ldots,A_m)<1$.
\end{enumerate}
\end{cor}

\begin{proof}
By Theorem~4.1(a), (c) implies (b), and
(b) implies (a) by definition.

Suppose that $\rho_{\mathbb T}\geq 1$.
By Lemma~3.1, there is a joint character
$a=(a_1,\ldots,a_m)$ such that
$\sum_{k=1}^m |a_k|\geq 1$.
Choose a common eigenvector $v\neq 0$
corresponding to $a$.
By Remark~1, we may assume $a_k\geq 0$
for every $k$.

Prescribe the constant boundary data
$\phi_\beta=v$ for $\beta\in H$.
The resulting solution has the form
$x_\alpha=t_\alpha v$, where
$t_\beta=1$ on $H$ and
\[
t_\alpha=\sum_{k=1}^m a_k t_{\alpha-e_k}.
\]
Since $\sum_{k=1}^m a_k\geq 1$,
induction gives $t_\alpha\geq 1$
at every interior point.
Thus $x_\alpha$ does not converge to zero
in the sense of Pringsheim.
The system is therefore not attractive,
proving (a) implies (c).
\end{proof}

\begin{rem}
The equivalence of attractivity and asymptotic
stability is not restricted to commuting matrices.
In fact, it holds for arbitrary coefficient
matrices under the present boundary and
convergence conventions, as established in
\cite{BourgetMcMillenAttractivity}.
\end{rem}

\section{Consequences and examples}
\label{sec:consequences}

We illustrate the three stability regimes in
Theorem~\ref{thm:classification} with examples
of commuting $3\times3$ matrices defining
three-dimensional discrete systems. These
examples highlight the role of the toral
spectral radius and show that nonsemisimplicity
affects stability only at the critical
spectral threshold.

Throughout the examples, $E_{rs}$ denotes the
$3\times3$ matrix with a $1$ in position $(r,s)$
and zeros elsewhere.

\begin{ex}[Asymptotic stability]
	\label{ex:asymptotic}
	Let $N=E_{12}+E_{23}$, and consider
	\[
	A_1=\frac16 I+\frac1{10}N,\qquad
	A_2=\frac18 I+\frac1{20}N^2,\qquad
	A_3=\frac1{12}I.
	\]
	The matrices commute since they are polynomials
	in $N$. Their joint spectrum consists of the
	single character
	\[
	a=\left(\frac16,\frac18,\frac1{12}\right),
	\qquad
	\|a\|_1=\frac38<1.
	\]
	Thus $\mathcal S(A_1,A_2,A_3)$ is
	asymptotically stable by
	Theorem~\ref{thm:classification}(a),
	even though its unique joint block is not
	semisimple.
\end{ex}

\begin{ex}[Neutral stability]
	\label{ex:neutral}
	Consider
	\[
	\begin{aligned}
		A_1&=
		\begin{bmatrix}
			1/2&0&0\\
			0&1/4&1/10\\
			0&0&1/4
		\end{bmatrix},\\[2mm]
		A_2&=
		\begin{bmatrix}
			1/3&0&0\\
			0&1/8&1/20\\
			0&0&1/8
		\end{bmatrix},\\[2mm]
		A_3&=
		\begin{bmatrix}
			1/6&0&0\\
			0&1/8&1/30\\
			0&0&1/8
		\end{bmatrix}.
	\end{aligned}
	\]
	These matrices commute and have two joint
	characters,
	\[
	a=\left(\frac12,\frac13,\frac16\right),
	\qquad
	b=\left(\frac14,\frac18,\frac18\right),
	\]
	satisfying
	\[
	\|a\|_1=1,\qquad \|b\|_1=\frac12.
	\]
	The critical block corresponding to $a$
	is one-dimensional and hence semisimple.
	The block corresponding to $b$ is not
	semisimple, but it is strictly subcritical.
	Consequently, the system is neutrally stable
	by Theorem~\ref{thm:classification}(b).
\end{ex}

\begin{ex}[Instability]
	\label{ex:unstable}
	Let $N=E_{12}+E_{23}$, and consider
	\[
	A_1=\frac12 I+N,\qquad
	A_2=\frac13 I-N,\qquad
	A_3=\frac16 I.
	\]
	These matrices commute and have a unique
	joint character
	\[
	a=\left(\frac12,\frac13,\frac16\right),
	\qquad \|a\|_1=1.
	\]
	Since the corresponding joint block is not
	semisimple, the system is unstable by
	Theorem~\ref{thm:classification}(c).
	
	Interestingly, this instability is not detected
	by the presence of a nonsemisimple unimodular
	eigenvalue of a toral pencil. Indeed,
	\[
	P(z)=
	\left(\frac{z_1}{2}
	+\frac{z_2}{3}
	+\frac{z_3}{6}\right)I
	+(z_1-z_2)N.
	\]
	For $z\in\T^3$, the spectral radius of $P(z)$
	equals one only when
	$z_1=z_2=z_3=\omega\in\T$.
	At these points,
	\[
	P(z)=\omega I,
	\]
	which is semisimple.
\end{ex}

We next obtain a simple sufficient condition
for asymptotic stability in terms of the
spectral radii of the individual coefficient
matrices.

\begin{cor}\label{cor:sum-radii}
	If
	\[
	\sum_{k=1}^m\rho(A_k)<1,
	\]
	then $\mathcal S(A_1,\ldots,A_m)$ is
	asymptotically stable.
\end{cor}

\begin{proof}
	For every joint character
	$a=(a_1,\ldots,a_m)$, the scalar $a_k$
	is an eigenvalue of $A_k$. Hence
	\[
	\|a\|_1
	=\sum_{k=1}^m|a_k|
	\leq\sum_{k=1}^m\rho(A_k).
	\]
	Taking the maximum over the joint spectrum
	and applying Lemma~\ref{rhochar}, we obtain
	\[
	\rho_{\mathbb T}(A_1,\ldots,A_m)
	\leq\sum_{k=1}^m\rho(A_k)<1.
	\]
	The conclusion follows from
	Theorem~\ref{thm:classification}(a).
\end{proof}

\begin{rem}
	The condition in Corollary~\ref{cor:sum-radii}
	is sufficient but not necessary for asymptotic
	stability. For instance, let
	\[
	A_1=\frac12 E_{11},\qquad
	A_2=\frac12 E_{22},\qquad
	A_3=\frac12 E_{33}.
	\]
	Then
	\[
	\sum_{k=1}^3\rho(A_k)=\frac32,
	\qquad
	\rho_{\mathbb T}(A_1,A_2,A_3)=\frac12.
	\]
	Thus the system is asymptotically stable,
	although the condition of the corollary
	is not satisfied.
	
	Moreover, the strict inequality in the
	corollary cannot be replaced by a non-strict
	one, as Example~\ref{ex:unstable} shows.
\end{rem}

The commutativity assumption is essential
in this corollary. As the following example
shows, the sum of the individual spectral
radii may vanish even when the associated
system is unstable.

\begin{ex}[Noncommuting matrices]
	\label{ex:noncommuting}
	Consider
	\[
	A_1=2E_{12},\qquad
	A_2=2E_{23},\qquad
	A_3=2E_{31}.
	\]
	Each matrix is nilpotent, so
	\[
	\rho(A_1)+\rho(A_2)+\rho(A_3)=0.
	\]
	However, the matrices do not commute.
	For $z=(z_1,z_2,z_3)\in\T^3$, we have
	\[
	P(z)=
	2\begin{bmatrix}
		0&z_1&0\\
		0&0&z_2\\
		z_3&0&0
	\end{bmatrix}.
	\]
	A direct calculation gives
	\[
	P(z)^3=8z_1z_2z_3I.
	\]
	Consequently,
	\[
	\rho(P(z))=2,\qquad z\in\T^3,
	\]
	and hence
	\[
	\rho_{\mathbb T}(A_1,A_2,A_3)=2>1.
	\]
	By the general instability criterion
	\eqref{eq:comm-instability},
	the system $\mathcal S(A_1,A_2,A_3)$
	is unstable.
\end{ex}

\section{Conclusion}

We have established a complete stability classification
for multidimensional discrete systems with commuting
coefficient matrices. The classification is determined
by the joint spectrum and the semisimplicity of the
critical joint blocks. In particular, while the toral spectral radius determines stability away from the
critical threshold, the nilpotent structure of the
critical joint generalized eigenspaces is decisive
at this threshold. Our results extend earlier
classifications for two-dimensional systems and
simultaneously diagonalizable matrix families.

While the present results provide a complete
classification for commuting coefficient matrices,
the corresponding classification for general
noncommuting matrices remains incomplete at the
critical spectral threshold. The general spectral
criteria settle the regimes $\rho_{\mathbb T}<1$
and $\rho_{\mathbb T}>1$, but a necessary and
sufficient characterization of Lyapunov stability
when $\rho_{\mathbb T}=1$ is not yet known.
Even in two discrete dimensions, the examples
and discussion in \cite[Sections~5 and~7]{BoMc26S}
show that natural spectral and semisimplicity
conditions do not suffice to characterize
Lyapunov stability without commutativity.

Our analysis assumes bounded boundary data and
attractivity in the sense of Pringsheim convergence.
An interesting direction for future research is to
investigate how the stability classification changes
under different assumptions on the boundary data,
such as restricting them to $c_0(\mathcal H;\C^n)$,
or under alternative notions of convergence.
In particular, requiring convergence as
$|\alpha|\to\infty$, rather than in the sense of
Pringsheim, may lead to different stability
conditions.

Another natural direction is to investigate analogous
stability characterizations for multidimensional
Roesser systems. A central difficulty is the
relationship between Roesser and Fornasini--Marchesini
representations, particularly in dimensions greater
than two, where compatibility conditions between
the two models become more involved. Understanding
whether the spectral approach developed here can be
extended to Roesser systems, and under what conditions
the relevant stability properties are preserved,
remains an interesting problem.

\end{document}